\documentclass[12pt]{article}
\usepackage{authblk}
\usepackage{amssymb,amsmath,amsthm}
\usepackage{enumitem}
\setlist[enumerate]{font=\upshape}
\usepackage{booktabs}
\usepackage{placeins}
\usepackage{microtype}
\usepackage{xurl}
\usepackage{authblk}
\usepackage{fancyhdr}
\usepackage[hidelinks]{hyperref}
\newtheorem{thm}{Theorem}[section]

\newtheorem{cor}[thm]{Corollary}
\newtheorem{lemma}[thm]{Lemma}

\theoremstyle{remark}

\theoremstyle{plain}

\DeclareMathOperator{\cod}{cod}
\DeclareMathOperator{\Irr}{Irr}
\DeclareMathOperator{\cd}{cd}

\newcommand{\codnl}{\operatorname{cod}_{\mathrm{nl}}}

\title{Finite $p$-groups with two nonlinear  codegrees}
\author[a]{Jiwei Zheng}
\author[a]{Heng Lv\thanks{Corresponding author: \texttt{lvh529@163.com}}}
\affil[a]{School of Mathematics and Statistics, Southwest University,
	Chongqing 400715, P.R. China}
\date{}

\begin{document}
\maketitle

\begin{abstract}
For an irreducible character $\chi$ of a finite group $G$, its codegree is
defined by $\cod(\chi)=|G:\ker\chi|/\chi(1)$. We  proved that finite $p$-groups in which all nonlinear irreducible
characters have exactly two codegrees have nilpotency class at most $4$.
\end{abstract}
\section{Introduction}

Let $G$ be a finite group, and let $\Irr(G)$ denote the set of its
	irreducible complex characters. Following Qian et al.~\cite{qian2007co},
	the codegree of $\chi\in\Irr(G)$ is defined by
	\[
	\cod(\chi)=\frac{|G:\ker\chi|}{\chi(1)}.
	\]
	We write $\cod(G)=\{\cod(\chi)\mid\chi\in\Irr(G)\}$ and
	$\cd(G)=\{\chi(1)\mid\chi\in\Irr(G)\}$. Alizadeh et al.~\cite{alizadeh2019groups} 
	characterized finite groups with at most three character codegrees. Liu and
	Yang~\cite{liu2021nonsolvable4,liu2021nonsolvable5} subsequently determined
	the nonsolvable finite groups with exactly four or five character codegrees.
	
	The codegrees of finite $p$-groups have been studied extensively. 
  Du and Lewis~\cite{DuLewis2016} obtained bounds on the 
  nilpotence class in terms of the largest character codegree. Finite $p$-groups 
  with exactly three character codegrees have nilpotence class at most $2$;
	Li and Qu~\cite{Li02102024} characterized these groups.
	Croome and Lewis~\cite{croome2020} proved that $p$-groups with exactly
	four character codegrees has nilpotence class at most $4$ under additional hypotheses.
	
We focus our attention on the codegrees of nonlinear characters.
Denote $\codnl(G)=\{\cod(\chi)\mid\chi\in\Irr(G),\ \chi(1)>1\}$. In \cite{zhengLvOneNonlinearCodegree2026}, 
we characterized the $p$-groups $G$ with $|\codnl(G)|=1$. We proved that
such a group $G$ has nilpotency class at most $2$ and that its derived
subgroup is elementary abelian. In this paper, we consider the case where $|\codnl(G)|=2$. 
Denoting the nilpotence class of $G$ by $c(G)$, we have the following result.
\begin{thm}\label{main}
Let $G$ be a finite $p$-group with $|\codnl(G)| = 2$. Then $c(G) \leq 4$.
\end{thm}

For a nontrivial $p$-group $G$, we have $\{1,p\}\subseteq\cod(G)$, and
$\cod(\chi)>p$ for every nonlinear $\chi\in\Irr(G)$. If $|\cod(G)| = 4$, then $|\codnl(G)| \leq 2$. 
Combining \cite[Main Theorem]{zhengLvOneNonlinearCodegree2026}, we have following corollary.

\begin{cor}
Let $G$ be a finite $p$-group with $|\cod(G)| = 4$. Then $c(G) \leq 4$.	
\end{cor}
\section{Basic results}
Our notation follows Isaacs~\cite{isaacsCharacterTheoryFinite1976} for character theory 
and Robinson~\cite{robinsonCourseTheoryGroups1996} for group theory.
For a finite group~$G$, let $G'=[G,G]$ and $G''=[G',G']$. The lower central series of~$G$ is defined 
by $\gamma_1(G)=G$ and $\gamma_{i+1}(G)=[\gamma_i(G),G]$ for $i\geq1$. If $G$ is a $p$-group, put
$\mho_1(G)=\langle g^p:g\in G\rangle$ and $\Omega_1(G)=\langle g\in G:g^p=1\rangle$.
For a finite metabelian group~$G$, put
\begin{equation*}
  \alpha(G)=\max\{\,|A|:G'\leq A\leq G,\ A\text{ is abelian}\,\}\,.
\end{equation*}

\begin{lemma}[Shoda]\label{lem:shoda}
Let $G$ be a finite metabelian group admitting a faithful irreducible character. For every faithful $\chi\in\Irr(G)$ and every maximal abelian subgroup~$A$ of~$G$ containing~$G'$, we have
\begin{equation*}
  \cod(\chi)=|A|=\alpha(G)\,.
\end{equation*}
\end{lemma}
\begin{proof}
Since $G'\leq A$, the subgroup~$A$ is normal in~$G$. By \cite[Proposition~2]{itoMonomialRepresentations1954}, $\chi(1)|A|=|G|$. Thus $\cod(\chi)=|G|/\chi(1)=|A|$ by faithfulness. Taking $A$ of largest order gives $\cod(\chi)=\alpha(G)$.
\end{proof}

\begin{lemma}\label{lem:abelian-subgroup-bound}
Let $G$ be a finite $p$-group with cyclic center. Let $A$ be an abelian subgroup of~$G$ 
such that $G'\leq A$ and $[A,G]\leq Z(G)$. 
Then
\begin{equation*}
  \alpha(G)\leq |G:A|\,|A\cap Z(G)|\,.
\end{equation*}
\end{lemma}
\begin{proof}
Since $Z(G)$ is cyclic, choose a faithful $\chi\in\Irr(G)$. 
Then $\chi_{Z(G)}=\chi(1)\lambda$ for some faithful linear character~$\lambda$ of~$Z(G)$. 
For $a\in A\setminus Z(G)$, choose $g\in G$ with $1\neq [a,g]\in Z(G)$. Then
$\chi(a)=\chi(a^g)=\chi(a[a,g])=\lambda([a,g])\chi(a)\,,
$so $\chi(a)=0$. Then
\begin{equation*}
  \chi(1)\leq [\chi_A,\chi_A]
  =\frac{|A\cap Z(G)|\,\chi(1)^2}{|A|}\,.
\end{equation*}
Thus $\chi(1)\geq |A:A\cap Z(G)|$. By Lemma~\ref{lem:shoda},
\begin{equation*}
  \alpha(G)=\frac{|G|}{\chi(1)}\leq |G:A|\,|A\cap Z(G)|\,.\qedhere
\end{equation*}
\end{proof}

\begin{lemma}[{\cite[Main Theorem]{zhengLvOneNonlinearCodegree2026}}]\label{lem:zheng-lv}
Let $G$ be a finite $p$-group with $|\codnl(G)|=1$. Then $c(G)=2$ and $G'$ is elementary abelian.
\end{lemma}

\begin{lemma}\label{cod^2geqGZ}
  Let $G$ be a finite group with faithful irreducible character $\chi$. Then $\cod(\chi)^2 \geq |G||Z(G)|$ and equality holds when $G$ has nilpotency class~$2$.
\end{lemma}
\begin{proof}
Since $\chi$ is faithful, $Z(\chi)=Z(G)$. 
By~\cite[Corollary~2.30 and Theorem~2.31]{isaacsCharacterTheoryFinite1976}, 
we have $\chi(1)^2\leq |G:Z(G)|$, with equality if $G/Z(G)$ is abelian. Hence
\begin{equation*}
  \cod(\chi)^2=\frac{|G|^2}{\chi(1)^2}\geq |G|\,|Z(G)|\,,
\end{equation*}
with equality if $c(G)=2$.
\end{proof}

\begin{lemma}\label{lem:cyclic-center-quotient}
Let $G$ be a finite $p$-group and let $N$ be a nontrivial normal subgroup of~$G$. If $Z(G/N)$ is cyclic, 
then $p\,|G/N|\,|Z(G/N)|\leq |G|\,|Z(G)|$.
\end{lemma}
\begin{proof}
Write $Z(G/N)=\langle xN\rangle$. Since $xN$ is central in~$G/N$, conjugation by~$x$ preserves each coset of~$N$. 
Every orbit has length a power of~$p$ at most~$|N|$, so its length divides~$|N|$. Thus $x^{|N|}\in Z(G)$, 
and the cyclic group $Z(G/N)/(Z(G)N/N)$ has order at most~$|N|$. Since $N\neq 1$ is normal in the $p$-group~$G$, 
we have $|N\cap Z(G)|\geq p$. Hence
\begin{equation*}
  |Z(G/N)|\leq |N|\,|Z(G)N/N|
  =\frac{|N|\,|Z(G)|}{|N\cap Z(G)|}
  \leq\frac{|N|\,|Z(G)|}{p}\,.
\end{equation*}
Multiplying by $p\,|G:N|$ gives the desired inequality.
\end{proof}

\section{Proof of main theorem}
For a finite group~$G$, put $f(G)=|G|\,|Z(G)|$. Throughout this section, we shall frequently use the following 
formula~\cite[5.1.11(i)]{robinsonCourseTheoryGroups1996}:
\begin{equation*}
  [\gamma_i(G),\gamma_j(G)]\leq\gamma_{i+j}(G)
  \qquad\text{for all } i,j\geq1\,.
\end{equation*}

\begin{lemma}\label{lem:cod1}
	Let $G$ be a finite $p$-group with $\codnl(G)= \{p^b\}$. Then the following holds:
	\begin{enumerate}[label=(\roman*)]
		\item\label{it:cod1-index} Let $G'\leq L \leq G$. If  $L$ has a subgroup of index $p$ not containing $G'$, 
    then $|G:L|\geq p^{b-1}$.
		\item\label{it:cod1-classes} Let $G'\leq L \leq G$. If $|x^G|\geq p^{b-1}$ for all $x\notin L$, 
    then $|G:L|\leq p^{2b-3}|G'|$
	\end{enumerate}
\end{lemma}
\begin{proof}
By Lemma~\ref{lem:zheng-lv}, we have $c(G)=2$ and $G'$ is elementary abelian. 
For a nonlinear $\chi\in\Irr(G)$, Lemma \ref{cod^2geqGZ} and \cite[Theorem 2.31]{isaacsCharacterTheoryFinite1976} 
imply $p^b=\cod(\chi)=\chi(1)\,|Z(G/\ker(\chi))|$.
Hence $1<\chi(1)\leq p^{b-1}$.\\

\noindent \ref{it:cod1-index} Let $\lambda\in\Irr(L)$ be such that
$\ker(\lambda)=M$ is the subgroup of index $p$ not containing $G'$ and $\chi\in\Irr(\lambda^G)$.
Since $G'\nsubseteq M$, $\chi$ is nonlinear. By Clifford's theorem,
\[
  L'\leq\bigcap_{g\in G}\ker(\lambda)^g=L\cap\ker(\chi).
\]
Let $\bar{G}=G/\ker(\chi)$. Thus $\bar{L}$ is abelian. Moreover,
\[
  \bar{L}\cap Z(\bar{G})
    =(L\cap Z(\chi))\ker(\chi)/\ker(\chi)
    \cong L\cap Z(\chi)/L\cap\ker(\chi).
\]
Since $|L\cap Z(\chi):L\cap\ker(\chi)| =o\!\left(\lambda_{L\cap Z(\chi)}\right) \leq o(\lambda)=p$,
applying Lemmas~\ref{lem:shoda} and~\ref{lem:abelian-subgroup-bound} to $\bar{G}$ gives
\[
  p^b=\alpha(\bar{G})\leq|\bar{G}:\bar{L}||\bar{L}\cap Z(\bar{G})|\leq p\,|G:L|.
\]

\noindent \ref{it:cod1-classes} Let $\chi\in\Irr(G)$ be such that $\chi(1)$ is maximal in $\cd(G)$ and set
$N=G'\cap\ker(\chi)$. Since $G'$ is elementary abelian, $|G':N|=p$.
For $\psi\in\Irr(G)$, write $\chi\psi=\sum_{\varphi\in\Irr(G)}n_\varphi\varphi$.
Since $\varphi(1)\leq\chi(1)$, we have
\begin{equation}\label{eq:product-bound}
  [\chi\psi,\chi\psi]
  =\sum_{\varphi}n_\varphi^2
  \geq\sum_{\varphi}n_\varphi
  \geq\psi(1)
  \geq\frac{\psi(1)^2}{p^{b-1}}\,.
\end{equation}
By~\cite[Corollary~2.30 and Theorem~2.31]{isaacsCharacterTheoryFinite1976}, $\chi$ vanishes on $G\setminus Z(\chi)$. If
$N\leq\ker(\psi)$, then for any $x$ with $\chi(x)\neq0$ we have
$[x,G]\leq N\leq \ker(\psi)$. This implies $|\psi(x)|=\psi(1)$. Combining this with~\eqref{eq:product-bound}, we obtain
\[
\begin{aligned}
  \sum_{\psi\in\Irr(G)}[\chi\psi,\chi\psi]
  &=\sum_{\psi\in\Irr(G/N)}[\chi\psi,\chi\psi]
    +\left(\sum_{\psi\in\Irr(G)}[\chi\psi,\chi\psi]
      -\sum_{\psi\in\Irr(G/N)}[\chi\psi,\chi\psi]\right)\\
  &\geq |G:N|+\frac{|G|-|G:N|}{p^{b-1}}.\\
  &=\frac{|G|}{p^{b-1}}+(1-\frac{1}{p^{b-1}})|G:N|.\\
  &=\frac{|G|}{p^{b-1}}+(1-\frac{1}{p^{b-1}})p|G:G'|.\\
\end{aligned}
\]
On the other hand, by the first and second orthogonality relations and
$|\chi(x)|\leq\chi(1)\leq p^{b-1}$, we have
\[
\begin{aligned}
  \sum_{\psi\in\Irr(G)}[\chi\psi,\chi\psi]
  &=\frac{1}{|G|}\sum_{x\in G}|\chi(x)|^2
      \sum_{\psi\in\Irr(G)}|\psi(x)|^2\\
  &=\sum_{x\in G}\frac{|\chi(x)|^2}{|x^G|}\\
  &\leq\sum_{x\in L}|\chi(x)|^2
    +\frac{1}{p^{b-1}}(\sum_{x\in G}|\chi(x)|^2-\sum_{x\in L}|\chi(x)|^2)\\
  &= \frac{|G|}{p^{b-1}}+(1-\frac{1}{p^{b-1}})\sum_{x\in L}|\chi(x)|^2.\\
  &\leq\frac{|G|}{p^{b-1}}+(1-\frac{1}{p^{b-1}})p^{2(b-1)}|L|.\\
\end{aligned}
\]
Comparing the two inequalities, we obtain $|G:L|\leq p^{2b-3}|G'|$.
\end{proof}

\begin{lemma}\label{lem:meta-c4}
Let $G$ be a finite metabelian $p$-group with nilpotency class $4$ and cyclic center. Then there exists a quotient 
$P$ with nilpotency class $3$ and cyclic center such that $\alpha(P)^2\leq f(G)$.
\end{lemma}
\begin{proof}
  Let $C=C_G(G')$ and $Z=Z(G)$. Since $c(G)=4$, we can choose $t\in G$ such that
$[t,\gamma_3(G)]\neq 1$. Define the map
\[
  \delta\colon C\to G',\qquad c\mapsto[c,t].
\] Clearly $\delta$ is a homomorphism satisfying $\delta(c^g)=\delta(c)^g$
for all $c\in C$ and $g\in G$. Let $\lambda$ be an extension to $G'$ of a faithful irreducible character of
$G'\cap Z$. Set $\mu=\lambda\circ\delta$; this is a linear character of $C$.
Let $\chi\in\Irr(\mu^G)$. Since $Z(G)\cap \ker(\lambda)=1$, $\cap_{g\in G}\ker(\lambda)^g=1$. 
Clifford's theorem yields that $\ker(\delta)=C\cap\ker(\chi)$.
Set $P=G/\ker(\chi)$. Since $\gamma_4(G)\subseteq\ker(\delta)$ and
$\gamma_3(G)\nsubseteq\ker(\delta)$ (by the choice of $t$), we have $c(P)=3$.

If $g\in I_G(\lambda)$, then $[G',g]\leq\ker(\lambda)$. Since $[G',g]$ is
normal in $G$,  $[G',g]=1$. Hence $I_G(\lambda)=C$. Let $U=\delta(C)$ and
$I=I_G(\lambda_U)$. By Gallagher's theorem, $\lambda_U$ has exactly
$|G':U|$ extensions to $G'$. For $x\in I$, we have $(\lambda^x)_U=(\lambda_U)^x=\lambda_U$.
 Thus these $\lambda^x$ are extensions of $\lambda_U$ to $G'$. Consequently, $|I:C|\leq |G':U|$.

Again, since $\delta$ commutes with conjugation,
$I=I_G(\lambda_U)=I_G(\mu)$. By Clifford's theorem,
$\chi(1)\geq |G:I|$. Hence, Lemma~\ref{lem:shoda} yields
\[
  \alpha(P)=\frac{|G:\ker(\chi)|}{\chi(1)}
  \leq\frac{|G:\ker(\delta)|}{|G:I|}
  =\frac{|G:C|\,|U|}{|G:I|}
  =|I:C|\,|U|
  \leq |G'|.
\]
On the other hand, $P'\cong\delta(G')$. Thus
$P'\cap Z(P)\cong\delta(G')\cap Z$. Since $[P',P]\leq Z(P)$, applying
Lemma~\ref{lem:abelian-subgroup-bound} to $P$ yields
\[
  \alpha(P)\leq |P:P'|\,|Z(P)\cap P'|\leq |G:G'|\,|Z|.
\]
Multiplying the two inequalities gives $\alpha(P)^2\leq f(G)$.
\end{proof}
\begin{lemma}\label{lem:c5}
  Let $G$ be a finite $p$-group with cyclic center and nilpotency class 5. If
$\codnl(G/\gamma_3(G))=\{p^b\}$, then $G$ has a quotient $P$ with cyclic center
and nilpotency class $3$ such that $p\alpha(P)^2\leq f(G)$.
\end{lemma}
\begin{proof}
  If $G''<\gamma_4(G)$, then $G''\gamma_5(G)<\gamma_4(G)$; otherwise
\[\gamma_4(G/G'')=\gamma_4(G)/G''=\gamma_5(G/G''),\]
 a contradiction. In this case
$G/G''\gamma_5(G)$ is a metabelian group of nilpotency class $4$. Choose a
quotient $Q$ of it of minimal order among those of nilpotency class $4$.
Applying the argument of Lemma~\ref{lem:meta-c4} to $Q$, we find a quotient $P$ of $Q$ of nilpotency
class $3$ with cyclic center such that $p\,\alpha(P)^2\leq p\,f(Q)\leq f(G)$ by Lemma~\ref{lem:cyclic-center-quotient}.

Now assume that $G''=\gamma_4(G)$. By the three-subgroup lemma,
\[
  \gamma_5(G)=[G',G',G]
  \leq [G',G,G']\,[G,G',G']
  =[\gamma_3(G),G']
  \leq\gamma_5(G).
\] By Lemma~\ref{lem:zheng-lv} and~\cite[5.2.5]{robinsonCourseTheoryGroups1996}, 
$\gamma_i(G)/\gamma_{i+1}(G)$ is elementary abelian for
$i=2,3,4,5$. Moreover, cyclic center implies $|\gamma_5(G)|=p$. In this case, we prove the conclusion in five steps.\\

\noindent Step 1. For $i=1,2$ and $x\in\gamma_i(G)$, put
\begin{equation*}
  L_i(x)=\{g\in G:[x,g]\in\gamma_{i+2}(G)\}\,.
\end{equation*}
That is,
\begin{equation*}
  L_i(x)/\gamma_{i+2}(G)=C_{G/\gamma_{i+2}(G)}\bigl(x\gamma_{i+2}(G)\bigr)\,.
\end{equation*}
Thus $|G:L_i(x)|=|(x\gamma_{i+2}(G))^{G/\gamma_{i+2}(G)}|$. We now prove the following implication:
\begin{equation}\label{eq:small-index}
  |G:L_i(x)|<p^{b-1}\ \Longrightarrow\ [x,G']\leq\gamma_{i+3}(G)\,.
\end{equation}
Let $L=L_i(x)$. If $|G:L|<p^{b-1}$, then Lemma~\ref{lem:cod1}\ref{it:cod1-index} together with~\cite[5.3.2]{robinsonCourseTheoryGroups1996} gives
$G'\leq\Phi(L)\gamma_3(G)$. Since $[x,L]\leq\gamma_{i+2}(G)$ and the
elementary abelian group $\gamma_{i+2}(G)/\gamma_{i+3}(G)$ is central, we
have $[x,L']\leq\gamma_{i+3}(G)$ and $[x,\mho_1(L)]\leq\gamma_{i+3}(G)$.
Since $[x,\gamma_3(G)]\leq\gamma_{i+3}(G)$, $[x,G']\leq[x,\Phi(L)\gamma_3(G)]\leq\gamma_{i+3}(G)$.\\

\noindent Step 2. Let $D=C_G\bigl(G'/\gamma_4(G)\bigr)\cap C_G\bigl(\gamma_3(G)/\gamma_5(G)\bigr)$.
We prove that
\begin{equation}\label{eq:index-D}
  |G:D|\leq p^{2b-3}\,|G':\gamma_3(G)|\,.
\end{equation}
Note that $G'\leq D$. By Lemma~\ref{lem:cod1}\ref{it:cod1-classes}, it suffices to show that, for every
$x\notin D$,
\[
  \bigl|(x\gamma_3(G))^{G/\gamma_3(G)}\bigr|=|G:L_1(x)|\geq p^{b-1}.
\]
If $|G:L_1(x)|<p^{b-1}$, then~\eqref{eq:small-index} gives
$[x,G']\leq\gamma_4(G)$. Since
\[
  [x,L_1(x),G],\ [L_1(x),G,x]\leq\gamma_4(G),
\]
the three-subgroup lemma gives $[x,G,L_1(x)]\leq\gamma_4(G)$. Hence
$L_2(y)\geq L_1(x)$ for every $y\in[x,G]$. Applying~\eqref{eq:small-index} again yields
$[x,G,G']\leq\gamma_5(G)$. Since
\[
  [x,G',G]\leq[\gamma_4(G),G]\,\gamma_5(G),
\]
the three-subgroup lemma gives $[x,\gamma_3(G)]\leq\gamma_5(G)$, that is,
$x\in D$. This completes the proof.\\

\noindent Step 3.  Let $C=C_G(G')\leq D$. Since $[G',\gamma_4(G)]=1$ and
$[G',\gamma_3(G)]=\gamma_5(G)$, we have $c(G/C)=3$. Hence we can choose a
maximal  $N\geq C$ such that $c(G/N)=3$. Let
$\bar G=G/N$. Then $Z(\bar G)$ is cyclic and $|\gamma_3(\bar G)|=p$. Let
$s=|Z(\bar G)\cap\bar G'|$ and $e=\exp(\gamma_4(G))$. Then $s,e\in\{p,p^2\}$.
We prove the following:
\begin{equation}\label{eq:alpha-bounds}
  \alpha(\bar G)\leq e\,|G:D|,\qquad
  \alpha(\bar G)\leq s\,|G:G'|\,.
\end{equation}

To apply Lemma~\ref{lem:abelian-subgroup-bound} to $\bar G$, we show respectively that $\bar D$ is
abelian, that $|\bar D\cap Z(\bar G)|\leq e$, and that
$[\bar D,\bar G]\leq Z(\bar G)$. Recalling the definition of $D$, we have
$[D,G']\leq\gamma_4(G)$ and $[D,\gamma_3(G)]\leq\gamma_5(G)$. Since
$[\gamma_4(G),G']=1$, we get $[D,G',G']=[G',D,G']=1$. The three-subgroup
lemma yields $[D,G',D]=[G',D,D]=1$ and then $[D,D,G']=1$.
Hence $D'\leq C$, so $\bar D$ is abelian. For any $d\in D$ and $y\in G'$,
since $[y,d]\in\gamma_4(G)$ and $[D,\gamma_4(G)]=1$, we have $[y,d^e]=[y,d]^e=1$.
Thus $D^e\leq C$. Since $Z(\bar G)$ is cyclic, we obtain
$|\bar D\cap Z(\bar G)|\leq e$. We now apply the three-subgroup lemma three times. From
$[G',D,G]\leq[\gamma_4(G),G]=\gamma_5(G)$ and
$[G,G',D]=[\gamma_3(G),D]\leq\gamma_5(G)$, we get
$[D,G,G']\leq\gamma_5(G)$. From
$[\gamma_3(G),D,G]\leq[\gamma_5(G),G]=1$ and
$[G,\gamma_3(G),D]=[\gamma_4(G),D]=1$, we get
$[D,G,\gamma_3(G)]=1$. Finally, from
$[G',[D,G],G]\leq[\gamma_5(G),G]=1$ and
$[G,G',[D,G]]=[\gamma_3(G),[D,G]]=1$, we get $[D,G,G,G']=1$. Therefore
$[D,G,G]\leq C$, that is, $[\bar D,\bar G]\leq Z(\bar G)$. Applying Lemma~\ref{lem:abelian-subgroup-bound}
to both $\bar G'$ and $\bar D$, we obtain
\[
  \alpha(\bar G)\leq e\,|\bar G:\bar D|\leq e\,|G:D|,
  \qquad
  \alpha(\bar G)\leq s\,|\bar G:\bar G'|\leq s\,|G:G'|.
\]\\

\noindent Step 4. Recall the notation $s=|Z(\bar G)\cap\bar G'|\in\{p,p^2\}$. We prove
\begin{equation}\label{eq:third-factor}
  |\gamma_3(G):\gamma_4(G)|\geq s\,p^{b-2}\,.
\end{equation}
Assume that $s=p$. Since $G''=\gamma_4(G)>\gamma_5(G)$, we can choose $x\in G'$ such
that $[x,G']\nleq\gamma_5(G)$. Then~\eqref{eq:small-index} gives $|G:L_2(x)|\geq p^{b-1}$.
Moreover, since $[x,G]\leq\gamma_3(G)$, all conjugates of $x\gamma_4(G)$
under $g\gamma_4(G)$ lie in the coset
$x\gamma_4(G)\,\gamma_3(G)/\gamma_4(G)$ of $G/\gamma_4(G)$. Hence
\[
  p^{b-1}\leq |G:L_2(x)|\leq |\gamma_3(G):\gamma_4(G)|.
\]
Assume that $s=p^2$. Choose $y\in G'$ such that
$Z(\bar G)\cap\bar G'=\langle yN\rangle$. Since $y^p\notin N$, we have
$y^p\notin C\leq N$. Thus there exists $z\in G'$ such that
\[
  1\neq[y^p,z]=[y,z]^p.
\]
Hence $[y,G']\nleq\gamma_5(G)$, so~\eqref{eq:small-index} again yields
$|G:L_2(y)|\geq p^{b-1}$. On the other hand,
$[y,G]\leq\gamma_3(G)\cap N$ (as
$Z(\bar G)\cap\bar G'=\langle yN\rangle$); similarly, we obtain
\[
  p^{b-1}\leq |G:L_2(y)|\leq |\gamma_3(G)\cap N:\gamma_4(G)|.
\]
Therefore
\[
  |\gamma_3(G):\gamma_4(G)|
  =|\gamma_3(G):\gamma_3(G)\cap N|\,
   |\gamma_3(G)\cap N:\gamma_4(G)|
  \geq|\gamma_3(\bar G)|\,p^{b-1}=p^b.
\]\\

\noindent Step 5. Recall the notation
$e=\exp(\gamma_4(G))\in\{p,p^2\}$. We prove
\begin{equation}\label{eq:fourth-term}
  |\gamma_4(G)|\geq e\,p^{b-1}\,.
\end{equation}
Let $B=\Omega_1(\gamma_4(G))$ and $L=C_G(B)$. Since $\gamma_4(G)$ is abelian,
$\mho_1(\gamma_4(G))\leq\gamma_5(G)$, and $|\gamma_5(G)|=p$, we have
\[
  |\gamma_4(G):B|=\frac{e}{p},
  \qquad
  |B:\gamma_5(G)|=\frac{|\gamma_4(G)|}{e}.
\]
We prove~\eqref{eq:fourth-term} in three steps.

First, we prove that $|G:L|\leq|B:\gamma_5(G)|$. Write
$|B:\gamma_5(G)|=p^r$ and
$B=\langle b_1,b_2,\dots,b_r,\gamma_5(G)\rangle$, where $b_i^p\in\gamma_5(G)$.
Since $\gamma_5(G)\leq Z(G)$, we have $L=\bigcap_{i=1}^r C_G(b_i)$.
Because $[b_i,G]\leq\gamma_5(G)$, we get $|b_i^G|\leq p$. Hence
\[
  |G:L|\leq\prod_{i=1}^r|G:C_G(b_i)|\leq p^r=|B:\gamma_5(G)|.
\]

Then we find $x\in\gamma_3(G)$ such that $x^p\in B$ and $[x,G']\neq 1$. Suppose
$e=\exp(\gamma_4(G))=p$, we finish since $\mho_1(\gamma_3(G))\leq\gamma_4(G)=B$ and
$[\gamma_3(G),G']=\gamma_5(G)\neq1$. 
Now assume that $e=p^2$. Since $\gamma_4(G)=G''$ is abelian, choose $u,v\in G'$ such that $[u,v]^p\neq1$.
Because $u^{p^3},v^{p^3}\in\gamma_5(G)$ and $|\gamma_5(G)|=p$, we can find
an integer $k$ such that $u^{p^3}=v^{kp^3}$. Set
$x=u^pv^{-kp}\in\gamma_3(G)$. Since $[x,v]=[u,v]^p\neq1$, this $x$
satisfies the requirements.

Finally, we prove that $|G:L|\geq p^{b-1}$. For any $g\in L$, since
$[x,g,x]=1$ (as $x\in\gamma_3(G)$) and $x^p\in B$, we have $[x,g]^p=[x^p,g]=1$.
Thus $[x,L]\leq B\leq Z(L)$. Consequently $[x,L']=1$ and
$[x,\mho_1(L)]=1$. Thus $\Phi(L)\gamma_3(G)\leq C_L(x)$.
However, $[x,G']\neq1$, so $G'\nleq\Phi(L)\gamma_3(G)$. Lemma~\ref{lem:cod1}\ref{it:cod1-index} gives
\[
  p^{b-1}\leq|G:L|\leq|B:\gamma_5(G)|=\frac{|\gamma_4(G)|}{e}.
\]

Multiplying the two inequalities in~\eqref{eq:alpha-bounds} and substituting~\eqref{eq:index-D}, \eqref{eq:third-factor}, and~\eqref{eq:fourth-term},
we obtain
\[
\begin{aligned}
  \alpha(\bar G)^2
  &\leq es|G:G'|\,|G:D|\\
  &\leq |G:\gamma_3(G)|\,s p^{b-2}\,e p^{b-1}\\
  &\leq |G:\gamma_3(G)|\,|\gamma_3(G):\gamma_4(G)|\,|\gamma_4(G)|
   =|G|.
\end{aligned}
\]
Since $|Z(G)|\geq p$, we obtain $p\,\alpha(\bar G)^2\leq f(G)$.
\end{proof}

Finally we are ready to prove the main theorem.

\begin{proof}[Proof of Theorem \ref{main} ]
Suppose that $\codnl(G)=\{p^b,p^a\}$ where $a>b$. Assume that $G$ is a minimal counterexample.
Then $c(G)=5$ and $Z(G)$ is cyclic. Let $\chi$ be a faithful irreducible character of $G$. 
By Lemma~\ref{cod^2geqGZ}, $f(G)\leq\cod(\chi)^2$. Let $\eta\in\Irr(G/\gamma_3(G))$ be nonlinear.
By Lemmas~\ref{cod^2geqGZ} and~\ref{lem:cyclic-center-quotient},
\[
  \cod(\eta)^2=f(G/\ker(\eta))\leq\frac{f(G)}{p}<\cod(\chi)^2.
\]
Hence $\cod(\eta)=p^b$ and $\cod(\chi)=p^a$. Since $\eta$ is arbitrary,
$\codnl(G/\gamma_3(G))=\{p^b\}$.
By Lemma~\ref{lem:c5}, there exists a quotient $P$ of $G$ with cyclic center and
nilpotency class $3$ such that $p\,\alpha(P)^2\leq f(G)$.

Since $Z(P)$ is cyclic, choose a faithful $\psi\in\Irr(P)$. As $c(P)=3$, the quotient $P/\gamma_3(P)$ is nonabelian.
 Let $\theta\in\Irr(P/\gamma_3(P))$ be nonlinear.  Since $\codnl(G/\gamma_3(G))=\{p^b\}$, we have $\cod(\theta)=p^b$.
Then  Lemmas~\ref{cod^2geqGZ} 
and~\ref{lem:cyclic-center-quotient} show that
\begin{equation*}
  p^{2b}=\cod(\theta)^2=f(P/\ker(\theta))\leq\frac{f(P)}{p}<\cod(\psi)^2\,.
\end{equation*}
It follows that $\cod(\psi)=p^a$. Note that $P'$ is abelian, so Lemma~\ref{lem:shoda} gives $\alpha(P)=\cod(\psi)=p^a$. Consequently,
\[
  p^{2a+1}=p\,\alpha(P)^2\leq f(G)\leq\cod(\chi)^2=p^{2a},
\]
a contradiction. This completes the proof.
\end{proof}
\bibliographystyle{plain}
\bibliography{ref2}
\end{document}